\documentclass[12pt,a4paper,reqno]{amsart}
\usepackage{cite}
\usepackage{amsmath,amssymb,amsfonts,amsthm,epsfig,graphicx}
\usepackage{graphicx,color}
\usepackage{url}
\usepackage{parskip}

\numberwithin{equation}{section}
\numberwithin{figure}{section}

\renewcommand{\epsilon}{\varepsilon}

\newtheorem{theorem}{Theorem}[section]

\newtheorem{corollary}[theorem]{Corollary}

\newtheorem*{theorem*}{Theorem}
\newtheorem*{corollary*}{Corollary}

\def\R{\mathbb R}

\allowbreak
\allowdisplaybreaks

\usepackage[backref=page]{hyperref}

\renewcommand*{\backref}[1]{}
\renewcommand*{\backrefalt}[4]{%
    \ifcase #1 (Not cited.)%
    \or        (Cited on page~#2.)%
    \else      (Cited on pages~#2.)%
    \fi}
    
\begin{document}

\title[Moving Planes for Bushfires]{The Method of Moving Planes \\ for a Non-local Bushfire Equation}

\author[S. Bell, S. Dipierro, and E. Valdinoci]{Sacha Bell
\and
Serena Dipierro
\and
Enrico Valdinoci}

\maketitle

{\scriptsize \begin{center} Department of Mathematics and Statistics\\
University of Western Australia\\ 35 Stirling Highway, WA6009 Crawley (Australia)\\
\end{center}
\bigskip

\begin{center}
E-mail addresses:
{\tt 23680324@student.uwa.edu.au},
{\tt serena.dipierro@uwa.edu.au},
{\tt enrico.valdinoci@uwa.edu.au}
\end{center}
}
\bigskip\bigskip
\begin{abstract}
We provide symmetry results for solutions to a non-local equation used in the study of bushfire propagation. Using the method of moving planes we obtain a new narrow region principle for the non-local equation on both bounded and unbounded domains. Our strategy combines classical symmetry techniques and bespoke methods from the literature on integral equations.
\end{abstract}

\section{Introduction \label{sec:B+MP}}

\subsection{Radial Symmetry for Bushfires}
Understanding the geometric patterns of bushfires is fundamental to advancing wildfire science and informing effective emergency management. By analysing fire shapes and their evolution, scientists and emergency responders can better anticipate fire behavior and develop strategies to protect the environment and human lives.

The goal of this paper is to show that, in a stationary regime, the temperature of a circular, homogeneous region of terrain affected by a bushfire, and maintained at a constant temperature at its boundary, is necessarily radially symmetric. 

This result is obtained as a byproduct of several more general symmetry and reflection results, which are based on the classical moving planes method and a suitable narrow region principle that we introduce for this purpose.

\subsection{The Classical Method of Moving Planes}
The method of moving planes was used by Gidas, Ni, and Nirenberg~\cite{gidasSymmetryRelatedProperties1979,gidasSymmetryPositiveSolutions1981} to study the symmetry of positive solutions to certain elliptic equations such as 
\begin{equation}
    \label{eqn:GNN-Symmetry}
    \begin{cases}
        \Delta u = f(u)\quad &{\mbox{ in }}\Omega, \\
        u=0\quad &{\mbox{ on }}\partial\Omega,
    \end{cases}
\end{equation}
for some bounded domain \(\Omega\). The technique was further refined by Berestycki and Nirenberg~\cite{berestyckiMethodMovingPlanes1991} to allow for more exotic bounded regions overcoming the difficulties found with corners by Gidas-Ni-Nirenberg. The works of Damascelli and others~\cite{damascelliMonotonicitySymmetrySolutions1998,damascelliSymmetryGroundStates1999,damascelliRegularityMonotonicitySymmetry2004} extend the method of moving planes to
equations involving the \(p\)-Laplacian.

The classical literature on the
moving planes typically requires some Lipschitz continuity assumption on the `source' term, \(f(u)\), present in \eqref{eqn:GNN-Symmetry}. Gidas-Ni-Nirenberg~\cite{gidasSymmetryRelatedProperties1979} remark that certain discontinuities are possible but the restrictions are quite severe. The topic of a non-Lipschitz `source' has been explored in the literature with Serra~\cite{serraRadialSymmetrySolutions2013} building on the work of Lions~\cite{lionsTwoGeometricalProperties1981} to allow for locally bounded \(f\). Dolbeault and Felmer~\cite{dolbeaultMonotonicityRadiallySymmetric2004}, as well as the references therein, give further examples of non-Lipschitz `sources'. Notably each result uses a local dependence on \(u\).


\subsection{A Bushfire Model}
The problem under consideration in this paper comes from a bushfire equation introduced in~\cite{dipierroSimpleEffectiveBushfire2024} involving a parabolic PDE, with subsequent theory developed in~\cite{dipierroExistenceTheoryBushfire2026,dipierroSelfsustainingTravelingFronts2026}. In this paper we are concerned with the elliptic `steady-state' version of the form
\begin{equation}
    \label{eqn:bushfire}
        -\Delta u(x) = \displaystyle\int_{\R^{n}}(u(y)-\Theta(y))_{+}\,K(x,y)\,dy + \big(\omega(x)\cdot\nabla u(x) \big)_{-}.
\end{equation}
The function~\(u\) describes the temperature of the fire with \(\Theta\) representing\footnote{For practical purposes, the ignition temperature \(\Theta \) can be thought of as higher than the environmental temperature outside the region of interest, which is normalized to zero (up to a translation in the units of measurement). However, this assumption is not required for the analysis presented in this paper.} an ignition temperature. The positive kernel~\(K\) models non-local interactions of fire lines, and \(\omega\) is a wind term allowing for transport of the fire. 

\subsection{Notation}To state our main results,
we employ the classical symmetry notation adopted
for the moving planes technique. Let \(\Omega\) be an open set in \(\R^{n}\) and, given~$\lambda\in\R$, let \(T_{\lambda}\) be the plane \[T_{\lambda}:=\{x\in \R^{n}\ \big\vert\ x_{1}=\lambda\},\] with \(H_{\lambda}\) the half-space \[H_{\lambda}:=\{x\in\R^{n}\ \big\vert\ x_{1}>\lambda\}.\]
Then we define the cap~\(\Sigma_{\lambda}\)
as 
    \begin{equation*}\Sigma_{\lambda}:=\{x\in \Omega\ \big\vert\ x_{1}>\lambda\},\end{equation*} 
with the reflection across the plane defined to be \(x^{\lambda}:=(2\lambda-x_{1},x_{2},\dots,x_{n})\) and the reflected cap defined by 
$$\Sigma_{\lambda}^{'}:=\{x^{\lambda}\in \R^n\ \big\vert\ x\in\Sigma_{\lambda}\}.$$ We remark that in certain cases, namely Theorems~\ref{thm:NRP_Wind} and~\ref{thm:symmetry_Wind} below, we take \(\Sigma_{\lambda}\) to be a subset of a cap with a slight abuse of notation.

We define the comparison function, denoted \(w^{\lambda}\), to be the difference \[w^{\lambda}(x):=u(x)-u(x^{\lambda}).\]

Finally we use the notation
\[f_{+}(x):=\max\left\{f(x),0\right\}\quad\text{ and }\quad
f_{-}(x):=\max\left\{-f(x),0\right\},\] to denote the positive and negative parts of a function.

\subsection{Main Results}\label{MAIRE:S} We now state the main results of this paper. We begin with one of the core technical contributions of this work, namely a version of the strong maximum principle for sets contained within a narrow slab.
We establish this result for the non-local equations used to model bushfires. Specifically, we have the following:

\begin{theorem}[Narrow region principle]
    \label{thm:NRP_Wind}
    Let \(\Omega\) be an open set in \(\R^{n}\).
Assume that~\(\Sigma_{\lambda}\) 
    is contained in the narrow region \[\Gamma :=\{x\in\R^{n}\ \big\vert\ \gamma - \delta < x_{1} < \gamma\},\] for some \(\gamma,\delta >0\).
    
    Assume that $\Sigma_\lambda$ is an open subset of~$\Omega\cap H_\lambda$.
    If~$\Sigma_\lambda\subsetneq\Omega\cap H_\lambda$, suppose additionally that 
\begin{equation}\label{PRO:DSX}
w^\lambda\leq0
\quad\hbox{on }H_\lambda\setminus\Sigma_\lambda.\end{equation}

Assume also
that~$\Sigma_\lambda'\subset\Omega$,
and that the restriction of~$w^\lambda_+$ to~$\Sigma_\lambda$ belongs to~$H^1_0(\Sigma_\lambda)$.
    
Let~$\Theta:\R^n\to\R$ be measurable and satisfy, for all~$y\in H_\lambda$,
$$\Theta(y)\geq\Theta(y^\lambda).$$

Let
\begin{equation}\label{ALTEKE}
K\in L^2(\Omega\times\Omega)
\end{equation}
be such that
$$K(x,y):=K_0(|x_1-y_1|,x_2,\dots,x_n,y_2,\dots,y_n)$$ for some measurable kernel~$K_0:R^{2n-1}\to[0,+\infty)$ 
such that, for all~$(x_2,\dots,x_n,y_2,\dots,y_n)\in\R^{2n-2}$, the map~$(0,+\infty)\ni \xi\mapsto K_{0}(\xi,x_2,\dots,x_n,y_2,\dots,y_n)$ is
non-increasing.

Let~\(\omega=(\omega_1,\dots,\omega_n)\in L^\infty(\R^{n},\,\R^{n})\) be
constant along the \(x_{1}\)-direction and 
such that~\(\omega_1(x) =0\)
for all \(x\in\Omega\).

    Assume that~$u\in H^{1}_{0}(\Omega)\cap C^{2}(\Omega)$ is a solution of
    \begin{equation*}
        \begin{cases}
            -\Delta u (x) = \displaystyle\int_{\R^{n}}(u(y)-\Theta(y))_{+}
            \,K(x,y) dy + \big(\omega(x)\cdot\nabla u(x) \big)_{-},\quad &x\in \Omega, \\
            u(x)= 0,\quad &x\in \R^n\setminus  \Omega.
        \end{cases}
    \end{equation*}
    
    Then, for sufficiently small \(\delta\), 
       \[w^{\lambda}\leq 0 \text{ in } \Sigma_{\lambda}.\]
       If in addition~$\Sigma_\lambda$ is connected, then
    \[w^{\lambda}< 0 \text{ in } \Sigma_{\lambda}\] unless~$ w^{\lambda}$ vanishes identically.
    
\end{theorem}

Interestingly, the set dealt with in Theorem~\ref{thm:NRP_Wind}
does not need to be bounded, which, in our opinion,
is beneficial both in terms of mathematical knowledge and for
practical applications.  Indeed, we point out that studying unbounded domains in bushfire propagation is not merely a mathematical curiosity. On the contrary, unbounded domains allow for the construction and analysis of traveling wave solutions (see~\cite{dipierroSelfsustainingTravelingFronts2026}), eliminate artificial boundary effects when they cannot be modeled from data (e.g., in the case of a large forest), isolate the behavior induced by physical effects such as ignition, radiation, and diffusion, and open the possibility of discovering universal scaling laws.

The next result establishes a reflection principle
for the bushfire equation. Its proof relies on the narrow region principle
in Theorem~\ref{thm:NRP_Wind} and the classical method of moving planes.

\begin{theorem}[Mirror symmetry]
    \label{thm:symmetry_Wind}
    Let \(\Omega\) be a convex and bounded open set in \(\R^{n}\) that is symmetric with respect to the hyperplane~$\{x_1=0\}$.
    
Let \(\Theta:\R^{n}\to\R\) be measurable and
even with respect to the hyperplane~$\{x_1=0\}$
and such that, for all~$(x_2,\dots,x_n)$, the map~$(0,+\infty)\ni x_1\mapsto \Theta(x_1,x_2,\dots,x_n)$ is
non-decreasing.

Let~$K\in L^2(\Omega\times\Omega)$ be such that
$$K(x,y):=K_0(|x_1-y_1|,x_2,\dots,x_n,y_2,\dots,y_n)$$ for some measurable kernel~$K_0:\R^{2n-1}\to[0,+\infty)$ 
such that, for all~$(x_2,\dots,x_n,y_2,\dots,y_n)\in\R^{2n-2}$, the map~$(0,+\infty)\ni \xi\mapsto K_{0}(\xi,x_2,\dots,x_n,y_2,\dots,y_n)$ is
non-increasing.

Let \(\omega=(\omega_1,\dots,\omega_n)\in L^\infty(\R^{n},\,\R^{n})\) be constant along the \(x_{1}\)-direction and such that~\(\omega_1(x) =0\) for all \(x\in\Omega\).

    Assume that~$u\in H^{1}_{0}(\Omega)\cap C^{2}(\Omega)$ is a solution of
    \begin{equation*}
        \begin{cases}
            -\Delta u (x) = \displaystyle\int_{\R^{n}}(u(y)-\Theta(y))_{+}\,K(x,y) dy + \big(\omega(x)\cdot\nabla u(x) \big)_{-},\quad &x\in \Omega, \\
            u(x)= 0,\quad &x\in \R^{n}\setminus\Omega,
        \end{cases}
    \end{equation*}
Then~$u$ is even with respect to the hyperplane~$\{x_1=0\}$.

Moreover, either $u\equiv0$, or
$$u(s,x')>u(t,x')$$
whenever $0\leq s<t$ and $(t,x')\in\Omega$.

The same conclusions hold if $\Omega$ is unbounded, provided that
\begin{equation}\label{eq:strip-wind}
\sup_{x\in\Omega}x_1<+\infty
\qquad{\mbox{and}}\qquad \sup_{x\in\Omega}x_1\|\omega\|_{L^\infty(\Omega)}<1.
\end{equation}
\end{theorem}

As customary in the theory of moving planes,
under radial symmetry assumptions for the model under consideration,
the mirror symmetry in every direction leads to the spherical
symmetry.  

We note that we must exclude the wind term as we require it to be orthogonal to every direction of reflection.

\begin{corollary}[Radial symmetry in bounded domains]
    \label{thm:symmetry_ball}
     Let \(\Theta\in\R\).
     Let $K(x,y):=K_0(|x-y|)$ for some non-negative and
non-increasing~\(K_0\) such that
\begin{equation}\label{15BISjnefkwhguiw49876bmfdbLLP}
\int_{B_1\times B_1} |K_0(|x-y|)|^2\,dx\,dy<+\infty.\end{equation}

    Assume that~$u\in H^{1}_{0}(B_{1})\cap C^{2}(B_{1})$ is a solution of 
    \begin{equation*}
        \begin{cases}
            -\Delta u (x) = \displaystyle\int_{\R^{n}}(u(y)-\Theta)_{+}\,K(x,y) dy,\quad &x\in B_{1}, \\
            u(x)= 0,\quad &x\in \R^{n}\setminus B_{1}.
        \end{cases}
    \end{equation*}

Then $u$ is radially symmetric. Also, if~$u\not\equiv0$, then~$u$ is radially
strictly decreasing in~$B_1$.
\end{corollary}

The next result addresses the radial symmetry of solutions
in the whole of~$\R^n$.

\begin{theorem}[Radial symmetry in the whole space]\label{prop:whole-fire}
Let $n\geq1$, let $\Theta>0$, and let~$K_0:(0,+\infty)\to[0,+\infty)$
be bounded, non-increasing, and with compact support.

Let~$u\in C^2(\R^n)$ satisfy
\begin{equation}\label{assumilimzero} \lim_{|x|\to+\infty}u(x)=0 \end{equation} and
\begin{equation}\label{assumilimzero2}
-\Delta u(x)=\int_{\R^n}(u(y)-\Theta)_+ K_0(|x-y|)\,dy
\quad\mbox{in }\R^n .
\end{equation}

If~$n\in\{1,2\}$, then~$u\equiv0$.

If~$n\geq3$, then either $u\equiv0$, or $u$ is radially symmetric and strictly decreasing in the radial variable about the point
\begin{equation}\label{IGBNS}
x_*=\frac{1}{|\{u>\Theta\}|}\int_{\{u>\Theta\}}x\,dx.
\end{equation}
\end{theorem}

In terms of bushfire propagation, the case
of practical interest is~$n=2$. In this situation, Theorem~\ref{prop:whole-fire} states that global stationary solutions of the bushfire equations
are rigid, and fixed by the value of the temperature far away from the ideal ignition center (that, in higher dimensions, is identified by~\eqref{IGBNS}).

\subsection{Suitability of Equation~\eqref{eqn:bushfire} to
the Method of Moving Planes}
On the one hand, equation~\eqref{eqn:bushfire} appears to lend itself quite nicely to the method of moving planes with \(u\) automatically being superharmonic due to the choice of a positive interaction kernel. We also notice that the term involving \(\nabla u\) should be rather well-behaved with an appropriate choice of the wind term,
thus not preventing, at least in principle,
the method of moving planes from being carried out in this case.

On the other hand,
however, equation~\eqref{eqn:bushfire} has a non-local dependence on the solution
and this requires a bespoke
treatment relying on specific techniques developed for non-local operators.

Also, as customary when dealing with moving planes,
to start we require some sort of narrow region principle. The equation is used both in this initial comparison and in the continuation argument. To this end, we consider a plane, \(T_{\lambda}\), with \( \lambda\ge 0 \) and aim to show for all \(x\in \Sigma_{\lambda}\) with \(\lambda\) sufficiently close to the boundary of \(\Omega\) that \(w^{\lambda}(x)< 0\) unless it is identically zero.
Chen, Li, and Ou~\cite{MR2200258, MR2222845} achieved a similar result by showing that the \(L^{p}\) norm of the difference function is less than or equal to itself multiplied by a constant dependent on the size of the cap.
We will emulate this method by performing a similar calculation on the difference function. However, we use a Poincar\'e inequality to show that the difference function is constant.

The case of unbounded domains also requires tailored techniques,
based on comparison with the fundamental solution.

\subsection{Future Works}
We intend to continue extending this work to the full parabolic equation while also attempting to include a convection term meant to emulate pyrogenic flow.
Further generalisations will also be explored in the form of substituting the Laplacian in~\eqref{eqn:bushfire} for a non-local operator.

\subsection{Organisation of the Paper}
The rest of this article presents the proofs of the main results
listed in Section~\ref{MAIRE:S}. In Section~\ref{SENAP}
we prove
the narrow region principle in Theorem~\ref{thm:NRP_Wind}, which
needs to address the specific features of the bushfire equation
under consideration. 

With the narrow region principle in hand, 
and with a custom-built analysis for the case of unbounded domains,
the proofs of the symmetry results
in
Theorem~\ref{thm:symmetry_Wind}, Corollary~\ref{thm:symmetry_ball}
and Theorem~\ref{prop:whole-fire} are presented in Section~\ref{SENAPLSY}.

\section{The Narrow Region Principle}\label{SENAP}

We now present the proof of the narrow region principle.

\begin{proof}[Proof of Theorem~\ref{thm:NRP_Wind}]
We first prove Theorem~\ref{thm:NRP_Wind} under the assumption that~$\Omega$ is bounded, and then we provide the necessary modifications
to also address the case of~$\Omega$ unbounded.

We observe that~$u_-\in H^1_0(\Omega)$. Thus, since~$-\Delta u\geq0$ in $\Omega$, we find that
$$0\leq -\int_{\Omega}\Delta u\,u_-\,dx
=-\int_\Omega|\nabla u_-|^2\,dx.$$
Thus $u_-=0$, and hence $u\geq0$ in $\R^n$.

Hence, when $\Sigma_\lambda=\Omega\cap H_\lambda$, 
\begin{equation}\label{cnxwyr3urfyhewj65748y65u48ifhdjbhnsRTYU}
 w^\lambda(x)=-u(x^\lambda)\leq0
\quad\hbox{for }x\in H_\lambda\setminus\Sigma_\lambda,\end{equation}
and when~$\Sigma_\lambda\subsetneq\Omega\cap H_\lambda$ the inequality in~\eqref{cnxwyr3urfyhewj65748y65u48ifhdjbhnsRTYU} holds true as well, due to~\eqref{PRO:DSX}.

We now claim that
 \begin{equation}\label{provatr3hfa68FGHJt49y}
 w^\lambda(x)\leq0 \quad{\mbox{ for all }} x\in \Sigma_\lambda.
 \end{equation}
    For the sake of a contradiction, suppose that there exists a set of non-zero measure contained in~$\Sigma_\lambda$ where~\(w^{\lambda}>0\). 
Then~\(w^{\lambda}_{+}\) is not identically \(0\) on \(\Sigma_{\lambda}\). 

   Letting \begin{equation}\label{notthetadeuforhfeg}
   U(x):=u(x)-\Theta(x),\end{equation} we notice that, for all \(x\in H_{\lambda}\),
   \begin{equation}\label{cbseyrewru453672gdhsavghdc-bxhejw}\begin{split}&
    U_+(x)-U_+(x^{\lambda})=
\big(u(x)-\Theta(x)\big)_+
-\big(u(x^{\lambda}) -\Theta(x^{\lambda})\big)_+ \\&\qquad
\leq \big(u(x)-u(x^{\lambda})-\Theta(x)
 +\Theta(x^{\lambda})\big)_+\leq  \big(u(x)-u(x^{\lambda})\big)_+= w^{\lambda}_+(x),
    \end{split}\end{equation}
    where the monotonicity properties of~$\Theta$ have been used. 
    
    We now compute, for all \(x\in\Sigma_{\lambda}\),
\begin{equation}
    \label{eqn:w_eqn}\begin{split}
    -\Delta w^{\lambda}(x) =& \int_{\R^{n}}U_{+}(y)K(x,y)\,dy - \int_{\R^{n}}U_{+}(y)K(x^{\lambda},y)dy\\
   &\qquad  +\big(\omega(x)\cdot\nabla u(x) \big)_{-} - \big(\omega(x^{\lambda})\cdot\nabla u(x^{\lambda}) \big)_{-}.
\end{split}\end{equation}

Now we consider the terms including the interaction kernel and we find, for all \(x\in\Sigma_{\lambda}\),
\begin{align*}
    &\int_{\R^{n}}U_{+}(y)K(x,y)\,dy - \int_{\R^{n}}U_{+}(y)K(x^{\lambda},y)dy \\
    &\quad\quad= \int_{\R^{n}}U_{+}(y)\left(K(x,y)-K(x^{\lambda},y)\right)dy \\
    &\quad\quad=\int_{H_{\lambda}}U_{+}(y)\left(K(x,y)-K(x^{\lambda},y)\right)dy + \int_{\R^{n}\setminus H_{\lambda}}U_{+}(y)\left(K(x,y)-K(x^{\lambda},y)\right)dy \\
    &\quad\quad= \int_{H_{\lambda}}U_{+}(y)\left(K(x,y)-K(x^{\lambda},y)\right)dy + \int_{H_{\lambda}}U_{+}(y^{\lambda})\left(K(x,y^{\lambda})-K(x^{\lambda},y^{\lambda})\right)dy.
\end{align*}

We notice that~$|x^\lambda_1-y^\lambda_1|=
|x_1-y_1|$, $x^\lambda_j=x_j$ and~$y^\lambda_j=y_j$
for all~$j\in\{2,\dots,n\}$. Thus, in light of the assumptions on~$K$,
$$ K(x^{\lambda},y^{\lambda})= K(x,y) $$
and similarly
$$ K(x^{\lambda},y)= K(x,y^{\lambda}).$$
Therefore, for all \(x\in \Sigma_{\lambda}\),
\begin{equation*}\begin{split}
    &\int_{\R^{n}}U_{+}(y)K(x,y)\,dy - \int_{\R^{n}}U_{+}(y)K(x^{\lambda},y)dy  \\
    &\quad\quad= \int_{H_{\lambda}}U_{+}(y)\left(K(x,y)-K(x^{\lambda},y)\right)dy - \int_{H_{\lambda}}U_{+}(y^{\lambda})\left(K(x,y)-K(x^{\lambda},y)\right)dy \\
    &\quad\quad=  \int_{H_{\lambda}}\left(U_{+}(y)-U_{+}(y^{\lambda})\right)\left(K(x,y)-K(x^{\lambda},y)\right)dy 
  .
\end{split}\end{equation*}

We also observe that, for all~$x\in\Sigma_\lambda$ and $y\in H_\lambda$,
we have that~$|x_1-y_1|\le|x^\lambda_1 -y_1|$, and thus,
thanks to the assumptions on~$K$,
\begin{equation}\label{chewti4yfuewgfucsjak865943} \begin{split}&
K(x,y)-K(x^{\lambda},y)
\\&=K_0(|x_1-y_1|, x_2,\dots,x_n,y_2,\dots,y_n)
-K_0(|x^\lambda_1 -y_1|, x_2,\dots,x_n,y_2,\dots,y_n)
\ge 0.\end{split}\end{equation} 

From~\eqref{cbseyrewru453672gdhsavghdc-bxhejw}, \eqref{chewti4yfuewgfucsjak865943}, and recalling~\eqref{cnxwyr3urfyhewj65748y65u48ifhdjbhnsRTYU} we thus find that
\begin{align}\begin{split}
    \label{eqn:Kint_estimate}
    \int_{\R^{n}}U_{+}(y)K(x,y)\,dy - \int_{\R^{n}}U_{+}(y)K(x^{\lambda},y)dy &\leq
 \int_{H_{\lambda}}w^{\lambda}_{+}(y)\left(K(x,y)-K(x^{\lambda},y)\right)dy \\
&\leq
   \int_{\Sigma_{\lambda}}w^{\lambda}_{+}(y)\left(K(x,y)-K(x^{\lambda},y)\right)dy.
\end{split}\end{align}

As a consequence of~\eqref{chewti4yfuewgfucsjak865943}
and the Cauchy-Schwarz inequality, 
we deduce from~\eqref{eqn:Kint_estimate} that
\begin{equation}\label{eqn:CS_P0001}\begin{split}
&\int_{\R^{n}\times\Sigma_\lambda}w^{\lambda}_{+}(x) U_{+}(y)\left(K(x,y)-K(x^{\lambda},y)\right)dydx \\
&\leq \int_{\Sigma_\lambda\times\Sigma_\lambda}
w^{\lambda}_{+}(x) w^{\lambda}_{+}(y)\left(K(x,y)-K(x^{\lambda},y)\right)dydx
   \\ &\leq \left(\int_{\Sigma_{\lambda}\times \Sigma_{\lambda}}\left(w^{\lambda}_{+}(x)\right)^{2}\left(w^{\lambda}_{+}(y)\right)^{2}dydx\right)^{\frac{1}{2}}
    \left(\int_{\Sigma_{\lambda}\times \Sigma_{\lambda}}\left(K(x,y)-K(x^{\lambda},y)\right)^{2}dydx\right)^{\frac{1}{2}} .
\end{split}\end{equation}

Now, using again~\eqref{chewti4yfuewgfucsjak865943} and the assumption in~\eqref{ALTEKE}, we conclude that
\begin{equation}\label{aggiunto09534985}
\int_{\Sigma_\lambda\times\Sigma_\lambda}
\big|K(x,y)-K(x^\lambda,y)\big|^2\,dy\,dx
\leq\int_{\Sigma_\lambda\times\Sigma_\lambda}|K(x,y)|^2\,dy\,dx
\leq\|K\|_{L^2(\Omega\times\Omega)}^2<+\infty.
\end{equation}
Plugging this information into~\eqref{eqn:CS_P0001}, we find that
\begin{equation}\label{eqn:CS_P000}
\int_{\R^{n}\times\Sigma_\lambda}w^{\lambda}_{+}(x) U_{+}(y)\left(K(x,y)-K(x^{\lambda},y)\right)dydx  \leq C  \|w^{\lambda}_{+}\|^{2}_{L^{2}(\Sigma_{\lambda})} .
\end{equation} 

We now make use of the Poincar\'e inequality for sets contained in a slab,
as stated in~\cite[Theorem~12.17]{MR3726909}.
For this, we notice that 
$$\Sigma_\lambda\subset\Gamma\cap H_\lambda.$$
As a consequence,
recalling also~\eqref{cnxwyr3urfyhewj65748y65u48ifhdjbhnsRTYU},
we see that
\begin{equation}\label{poincare58734thgef}
\|w^{\lambda}_{+}\|^{2}_{L^{2}(\Sigma_{\lambda})}
= \|w^{\lambda}_{+}\|^{2}_{L^{2}(\Gamma\cap H_\lambda)}
\le C\delta^2\int_{ \Gamma\cap H_\lambda}|\nabla w^{\lambda}_{+}(x)|^{2}dx
=C\delta^2
\int_{\Sigma_{\lambda} }|\nabla w^{\lambda}_{+}(x)|^{2}dx.
\end{equation}
Using this in~\eqref{eqn:CS_P000} we thus find that
\begin{equation}
    \label{eqn:CS_P}
    \int_{\R^{n}\times\Sigma_\lambda}w^{\lambda}_{+}(x) U_{+}(y)\left(K(x,y)-K(x^{\lambda},y)\right)dydx  \\
     \leq C \delta^{2}\int_{\Sigma_{\lambda}}|\nabla w^{\lambda}_{+}(x)|^{2}dx,
\end{equation}
up to a renaming of \(C\).

We now consider the difference between the gradient terms, multiply by \(w^{\lambda}_{+}\), integrate over~\(\Sigma_{\lambda}\), and find
\begin{equation}\label{bc4835uweguASDFG56}\begin{split}
&\int_{\Sigma_{\lambda}}w^{\lambda}_{+}(x)\bigg( \big(\omega(x)\cdot\nabla u(x) \big)_{-} - \big(\omega(x^{\lambda})\cdot\nabla u(x^{\lambda}) \big)_{-}\bigg) dx \\
    &\quad\quad\leq \int_{\Sigma_{\lambda}}w^{\lambda}_{+}(x) \bigg(\omega(x)\cdot\nabla u(x) - \omega(x^{\lambda})\cdot\nabla u(x^{\lambda}) \bigg)_{-} dx 
.\end{split}\end{equation}

Since \(\omega(x)\) is constant in the \(x_{1}\)-direction and orthogonal to~$e_1$, we see that
\begin{equation}\label{strongr3ufhake675493ghsej09876}\begin{split}
\omega(x)\cdot\nabla u(x) - \omega(x^{\lambda})\cdot\nabla u(x^{\lambda}) &=
\sum_{i=1}^{n}\omega_{i}(x)\partial_{i} u(x) - \sum_{i=1}^{n}\omega_{i}(x^{\lambda})\partial_{i}u(x^{\lambda}) \\
&=\sum_{i=1}^{n}\omega_{i}(x)\Big(\partial_{i} u(x)-\partial_{i}u(x^{\lambda}) \Big)\\
&=\sum_{i=2}^{n}\omega_{i}(x)\Big(\partial_{i} u(x)-\partial_{i}u(x^{\lambda}) \Big)\\
&=
\sum_{i=2}^{n}\omega_{i}(x)\partial_{i} w^\lambda (x)\\
&=
\sum_{i=1}^{n}\omega_{i}(x)\partial_{i} w^\lambda (x)\\
&=\omega(x)\cdot\nabla w^\lambda (x).
\end{split}\end{equation}
Using this information
in~\eqref{bc4835uweguASDFG56}, we find that
\begin{eqnarray*}&&
\int_{\Sigma_{\lambda}}w^{\lambda}_{+}(x) \bigg[\big(\omega(x)\cdot\nabla u(x) \big)_{-} - \big(\omega(x^{\lambda})\cdot\nabla u(x^{\lambda}) \big)_{-}\bigg] dx\\&&\qquad\leq  \int_{\Sigma_{\lambda}}w^{\lambda}_{+}(x) \big(\omega(x)\cdot\nabla w^{\lambda} (x)\big)_- dx\\&&\qquad
\leq
  \int_{\Sigma_{\lambda}}w^{\lambda}_{+}(x) \big|\omega(x)\cdot\nabla w^{\lambda} (x)\big| dx.
\end{eqnarray*}
From the Cauchy-Schwarz inequality and the Poincar\'e inequality in~\eqref{poincare58734thgef}, we
obtain that
\begin{align*}
    \int_{\Sigma_{\lambda}}w^{\lambda}_{+}(x) \big|\omega(x)\cdot\nabla w^{\lambda} (x)\big| dx 
    &\leq \|\omega\|_{L^{\infty}(\Sigma_{\lambda})}
    \|w^{\lambda}_{+}\|_{L^{2}(\Sigma_{\lambda})}\|\nabla w^{\lambda}_{+}\|_{L^{2}(\Sigma_{\lambda})}\\
    &\leq C\|\omega\|_{L^{\infty}(\Sigma_{\lambda})} \delta \int_{\Sigma_{\lambda}}|\nabla w^{\lambda}_{+}(x)|^{2}dx.
\end{align*}

From this, \eqref{eqn:w_eqn} and~\eqref{eqn:CS_P} we thereby find that
\begin{equation}\label{cnewti4etgfvbfkes76543wqsa}
\begin{split} &-\int_{\Sigma_{\lambda}}w^{\lambda}_{+}(x)\Delta w^{\lambda}(x) dx\\&\leq
  \int_{\R^{n}\times\Sigma_\lambda}w^{\lambda}_{+}(x) U_{+}(y)\left(K(x,y)-K(x^{\lambda},y)\right)dydx 
\\&\qquad\quad+ \int_{\Sigma_{\lambda}}w^{\lambda}_{+}(x) \big|\omega(x)\cdot\nabla w^{\lambda} (x)\big|dx \\
&\le C\delta\big(\delta+
\|\omega\|_{L^{\infty}(\Sigma_{\lambda})}\big) \int_{\Sigma_{\lambda}}|\nabla w^{\lambda}_{+}(x)|^{2}dx.
\end{split}
\end{equation}

By hypothesis, we have that~$w^\lambda_+\in H^1_0(\Sigma_\lambda)$,
therefore
\begin{equation}\label{eqn:w+_IBP}
-\int_\Omega \Delta w^\lambda\,w^\lambda_+\,dx
=\int_{\Sigma_\lambda}\nabla w^\lambda\cdot\nabla w^\lambda_+\,dx
=\int_{\Sigma_\lambda}|\nabla w^\lambda_+|^2\,dx.
\end{equation}

This and~\eqref{cnewti4etgfvbfkes76543wqsa} entail that
\begin{equation}\label{ENE:YHSqeq2} \int_{\Sigma_{\lambda}}|\nabla w^{\lambda}_{+}(x)|^{2}dx\leq
C\delta\big(\delta+
\|\omega\|_{L^{\infty}(\Sigma_{\lambda})}\big) \int_{\Sigma_{\lambda}}|\nabla w^{\lambda}_{+}(x)|^{2}dx.\end{equation}

Now we take \(\delta\) and the 
narrow region to be sufficiently small such that 
\[C\delta\left(\delta+\|\omega\|_{L^{\infty}(\Sigma_{\lambda})}\right)\le \frac{9}{10}.\] 
In this way, we get that 
\begin{equation*}
    \int_{\Sigma_{\lambda}}|\nabla w^{\lambda}_{+}(x)|^{2}dx\leq \frac{9}{10}\int_{\Sigma_{\lambda}}|\nabla w^{\lambda}_{+}(x)|^{2}dx.
\end{equation*}
As a result, we get that~$\|\nabla w^\lambda_+\|_{L^2(\Sigma_\lambda)}=0$. By~\eqref{poincare58734thgef}, we obtain $\|w^\lambda_+\|_{L^2(\Sigma_\lambda)}=0$, and hence $w^\lambda\leq0$ in~$\Sigma_\lambda$, contradicting our assumption.
This establishes the claim in~\eqref{provatr3hfa68FGHJt49y}.

We now show that~$w^\lambda<0$ in~$\Sigma_\lambda$ unless~$w^\lambda$ vanishes identically.
For this, we recall from~\eqref{eqn:w_eqn} and~\eqref{eqn:Kint_estimate}
that, for all~$x\in\Sigma_\lambda$,
\begin{equation*}\begin{split}
    -\Delta w^{\lambda}(x) \le & \int_{\Sigma_{\lambda}}w^{\lambda}_{+}(y)\left(K(x,y)-K(x^{\lambda},y)\right)dy\\
   &\qquad  +\big(\omega(x)\cdot\nabla u(x) \big)_{-} - \big(\omega(x^{\lambda})\cdot\nabla u(x^{\lambda}) \big)_{-}.
\end{split}\end{equation*}
Hence, in light of~\eqref{provatr3hfa68FGHJt49y},
\begin{equation*}
    -\Delta w^{\lambda}(x) \le \big(\omega(x)\cdot\nabla u(x) \big)_{-} - \big(\omega(x^{\lambda})\cdot\nabla u(x^{\lambda}) \big)_{-}.
    \end{equation*}
    
Now we recall~\eqref{strongr3ufhake675493ghsej09876} and we see that   
\begin{eqnarray*}
\big(\omega(x)\cdot\nabla u(x) \big)_{-} - \big(\omega(x^{\lambda})\cdot\nabla u(x^{\lambda}) \big)_{-}&\le&
\Big(\omega(x)\cdot\nabla u(x) -\omega(x^{\lambda})\cdot\nabla u(x^{\lambda}) \Big)_{-}\\&=&
\big(\omega(x)\cdot\nabla w^\lambda (x)\big)_- .
\end{eqnarray*}
As a result,
\begin{equation}\label{ewwtu43it67584GHJjejutiy4gi3876}
    -\Delta w^{\lambda}(x) \le \big(\omega(x)\cdot\nabla w^\lambda (x)\big)_-\le b^\lambda(x)\cdot\nabla w^\lambda(x),
    \end{equation}
    where
\begin{equation}\label{ewwtu43it67584GHJjejutiy4gi38762} b^\lambda(x):=\begin{cases}\displaystyle
   \frac{| \omega(x)|\nabla w^\lambda (x)}{|\nabla w^\lambda (x)|}
   &{\mbox{ if }} \nabla w^\lambda(x)\neq0,\\
    0 &{\mbox{ if }} \nabla w^\lambda(x)=0.
    \end{cases}  \end{equation}
Notice that~$b^\lambda\in L^\infty(\R^n,\R^n)$.
    
Hence, we are in the position of employing the strong maximum principle 
(see e.g.~\cite[Theorem~3.5 or Theorem~8.19]{gilbargEllipticPartialDifferential2001}) and obtain the desired claim
in the case of~$\Omega$ bounded.

We now address the case of~$\Omega$ unbounded.
For this, we notice that once one obtains formula~\eqref{ENE:YHSqeq2},
the conclusion follows as in the case of bounded domains.
Hence, our aim is now
to justify the calculations that lead to~\eqref{ENE:YHSqeq2},
via a suitable cut-off function argument. 

For this, we recall that~$u\in H^1_0(\Omega)$, and therefore~$w^\lambda\in H^1(\R^n)$.
Now, for all~$x\in\Sigma_\lambda$, we set
\begin{equation}\label{dtoLDes33e2eltl2:AS2dSw20}G^\lambda(x):=\int_{\Sigma_\lambda}w^\lambda_+(y)
\big(K(x,y)-K(x^\lambda,y)\big)\,dy.\end{equation}
By~\eqref{chewti4yfuewgfucsjak865943}, we deduce that~$G^\lambda$ is nonnegative and, recalling also~\eqref{aggiunto09534985},
\begin{equation}\label{dtoLDes33e2eltl2:AS2dSw2}
\begin{split}
\|G^\lambda\|_{L^2(\Sigma_\lambda)}
&\leq\left(\int_{\Sigma_\lambda\times\Sigma_\lambda}
\big|K(x,y)-K(x^\lambda,y)\big|^2\,dy\,dx\right)^{1/2}
\|w^\lambda_+\|_{L^2(\Sigma_\lambda)}\\
&\leq C\|w^\lambda_+\|_{L^2(\Sigma_\lambda)}.
\end{split}
\end{equation}

Moreover, using~\eqref{eqn:w_eqn}, \eqref{eqn:Kint_estimate} and~\eqref{strongr3ufhake675493ghsej09876},
we find that
\begin{equation}\label{S2LM3D:W123r}
-\Delta w^\lambda\leq G^\lambda+|\omega\cdot\nabla w^\lambda|
\quad\hbox{in }\Sigma_\lambda.\end{equation}

Now, let~$\chi_R\in C^\infty_c(B_{2R},[0,1])$ with~$\chi_R=1$ in $B_R$,
and~$|\nabla\chi_R|\leq C/R$, for some~$C>0$. We test~\eqref{S2LM3D:W123r} against~$\chi_R^2w^\lambda_+$
and, recalling~\eqref{eqn:w+_IBP}, we conclude that
\begin{equation}\label{dtoLDes33e2elt}
\begin{split}
&\int_{\Sigma_\lambda}\chi_R^2|\nabla w^\lambda_+|^2\,dx
+2\int_{\Sigma_\lambda}\chi_Rw^\lambda_+
\nabla w^\lambda_+\cdot\nabla\chi_R\,dx
= \int_{\Sigma_\lambda}\nabla w^\lambda\cdot \nabla(\chi_R^2w^\lambda_+)\,dx
\\
&\qquad\quad\leq\int_{\Sigma_\lambda}\chi_R^2w^\lambda_+G^\lambda\,dx
+\int_{\Sigma_\lambda}\chi_R^2w^\lambda_+
|\omega\cdot\nabla w^\lambda|\,dx.
\end{split}\end{equation}

We now want to take the limit of this expression as~$R\to+\infty$.
To this end, we observe that
\begin{equation}\label{lsqw:POJ2SL}
\begin{split}
&\lim_{R\to+\infty}\left|\int_{\Sigma_\lambda}\chi_Rw^\lambda_+
\nabla w^\lambda_+\cdot\nabla\chi_R\,dx\right|
\leq\lim_{R\to+\infty}\frac{C}{R}
\|w^\lambda_+\|_{L^2(\Sigma_\lambda\setminus B_R)}
\|\nabla w^\lambda_+\|_{L^2(\Sigma_\lambda\setminus B_R)}=0.
\end{split}
\end{equation}

Besides, by~\eqref{dtoLDes33e2eltl2:AS2dSw2},
\begin{equation*}
\int_{\Sigma_\lambda}w^\lambda_+G^\lambda\,dx
\leq C\|w^\lambda_+\|_{L^2(\Sigma_\lambda)}^2\end{equation*}
and also\begin{equation*}
\int_{\Sigma_\lambda}w^\lambda_+|\omega\cdot\nabla w^\lambda|\,dx
\leq\|\omega\|_{L^\infty(\Sigma_\lambda)}
\|w^\lambda_+\|_{L^2(\Sigma_\lambda)}
\|\nabla w^\lambda_+\|_{L^2(\Sigma_\lambda)},
\end{equation*}
therefore, by the dominated convergence theorem,
\begin{equation*}
\begin{split}\lim_{R\to+\infty}
\int_{\Sigma_\lambda}\chi_R^2|\nabla w^\lambda_+|^2\,dx
&=\int_{\Sigma_\lambda}|\nabla w^\lambda_+|^2\,dx,\\ \lim_{R\to+\infty}
\int_{\Sigma_\lambda}\chi_R^2w^\lambda_+G^\lambda\,dx
&=\int_{\Sigma_\lambda}w^\lambda_+G^\lambda\,dx,\\
{\mbox{and }}\qquad\lim_{R\to+\infty}
\int_{\Sigma_\lambda}\chi_R^2w^\lambda_+|\omega\cdot\nabla w^\lambda|\,dx
&=\int_{\Sigma_\lambda}w^\lambda_+|\omega\cdot\nabla w^\lambda|\,dx.
\end{split}
\end{equation*}

These observations and~\eqref{lsqw:POJ2SL}
allow us to
pass to the limit in~\eqref{dtoLDes33e2elt}.
Hence, recalling~\eqref{poincare58734thgef}, we obtain
\begin{equation}\label{e29okeKAMSjowdeHAYasegy}
\begin{split}
\int_{\Sigma_\lambda}|\nabla w^\lambda_+|^2\,dx
&\leq C\|w^\lambda_+\|_{L^2(\Sigma_\lambda)}^2
+\|\omega\|_{L^\infty(\Sigma_\lambda)}
\|w^\lambda_+\|_{L^2(\Sigma_\lambda)}
\|\nabla w^\lambda_+\|_{L^2(\Sigma_\lambda)}\\
&\leq C\delta\big(\delta+\|\omega\|_{L^\infty(\Sigma_\lambda)}\big)
\int_{\Sigma_\lambda}|\nabla w^\lambda_+|^2\,dx,
\end{split}
\end{equation} from which we conclude as in the bounded case.
\end{proof}

\section{Applications to Symmetry Results}\label{SENAPLSY}

We now use Theorem~\ref{thm:NRP_Wind} to establish several symmetry results. Once the narrow region principle has been established in Theorem~\ref{thm:NRP_Wind}, the remaining proofs follow naturally from the classical method of moving planes.

For technical convenience, we depart from the method of Gidas, Ni, and Nirenberg in~\cite{gidasSymmetryRelatedProperties1979} in favour of the method introduced by Berestycki-Nirenberg~\cite{berestyckiMethodMovingPlanes1991} as well as a bespoke treatment
which uses a small-measure comparison argument for continuation. This not only provides a simpler argument without the explicit use of the Hopf Lemma, but it also allows for more general domains and is widely used in the literature.

\begin{proof}[Proof of Theorem~\ref{thm:symmetry_Wind}]
We first consider the case in which~$\Omega$ is bounded.
If $u\equiv0$, the conclusion is immediate. 
Otherwise, the strong maximum principle gives that
\begin{equation}\label{sdfgWEWEWEcnwqhuweigieir768458t0}
{\mbox{$u>0$ in~$\Omega$.}}\end{equation}

Now we begin the moving planes argument with \(\lambda\geq0\). We recall that~$ w^{\lambda}(x)\leq 0$
for all~\(x\in H_{\lambda}\setminus\Sigma_{\lambda}\), thanks to~\eqref{cnxwyr3urfyhewj65748y65u48ifhdjbhnsRTYU}.

Moreover, for all~$\lambda\geq0$ and~$y\in H_\lambda$, we have that~$|2\lambda-y_1|\leq y_1$. Hence, by
the evenness and monotonicity assumptions on~$\Theta$, we see that~$\Theta(y^\lambda)\leq\Theta(y)$. 
   
For any~$\lambda\geq0$, by the convexity and symmetry assumptions on~$\Omega$, we have that~$\Sigma_\lambda'\subset\Omega$. Notice also that~$w^\lambda_+\in H^1_0(\Sigma_\lambda)$ and, for every~$\lambda<\sup_{x\in\Omega}x_1$ sufficiently close to this supremum, Theorem~\ref{thm:NRP_Wind} therefore yields that, for all~$x\in\Sigma_\lambda$,
$$w^{\lambda}(x)\leq 0.$$    

We let $$a:=\sup_{x\in\Omega}x_1$$ and define
\begin{equation}\label{deflambdazeromint84939}
\lambda_0:=
\inf\big\{\lambda\in[0,a)\,\vert\,
w^\mu\leq0\ \hbox{in }\Sigma_\mu
\ \hbox{for every }\mu\in(\lambda,a)\big\}.\end{equation}
By continuity, we have that~$w^{\lambda_0}\leq0$ in~$\Sigma_{\lambda_0}$.

We also notice that,
for any~$\mu\in(0,a)$, 
\begin{equation}\label{CANSDWA}
{\mbox{$w^\mu$ cannot vanish identically in $\Sigma_\mu$. }}\end{equation}
Indeed, by the convexity and symmetry assumptions on~$\Omega$, we have that its horizontal sections have the form
$$
\{t \,\vert\,(t,x')\in\Omega\}=(-\ell(x'),\ell(x')).$$
We choose a section with $\ell(x')>\mu$.
If, by contradiction, $w^\mu\equiv0$, recalling also~\eqref{sdfgWEWEWEcnwqhuweigieir768458t0}
we would have that
$$0=\lim_{t\nearrow\ell(x')}u(t,x')
=u(2\mu-\ell(x'),x')>0,$$
which is a contradiction.
The proof of~\eqref{CANSDWA} is thereby complete.
    
    We now claim that \begin{equation}\label{vewt430yugopew}
    \lambda_{0}=0.\end{equation} Suppose for a contradiction that \(\lambda_{0}>0\). Then, we recall from~\eqref{ewwtu43it67584GHJjejutiy4gi3876} and~\eqref{ewwtu43it67584GHJjejutiy4gi38762} that, for all~$x\in\Sigma_{\lambda_0}$,
    $$
    -\Delta w^{\lambda_0} (x)\le b^{\lambda_0}(x)\cdot\nabla w^{\lambda_0}(x), $$
    with~$b^{\lambda_0}\in L^\infty(\R^n,\R^n)$.
     The strong maximum principle in~\cite[Theorem~3.5 or Theorem~8.19]{gilbargEllipticPartialDifferential2001} then implies that~\(w^{\lambda_{0}}(x)<0\) in~\(\Sigma_{\lambda_{0}}\). 

Now, for all~$\lambda\in[0,a)$, let
\begin{equation}\label{PPPcnajw2345tgjhsgvajedfywug}
E_\lambda:=\big\{x\in\Sigma_\lambda \,\vert\,w^\lambda(x)>0\big\}.
\end{equation}
By the Faber-Krahn inequality (see e.g.~\cite[Theorem~1.1]{danersKrahnProofRayleigh2011}), applied to~$w^\lambda_+\in H^1_0(\Sigma_\lambda)$, we know that
\begin{equation}\label{dtoLPOIN2}
\|w^\lambda_+\|_{L^2(\Sigma_\lambda)}
\leq C_n|E_\lambda|^{1/n}
\|\nabla w^\lambda_+\|_{L^2(\Sigma_\lambda)},
\end{equation} for some~$C_n>0$ depending on the dimension~$n$.

Testing~\eqref{eqn:w_eqn} with~$w^\lambda_+$, and recalling~\eqref{eqn:Kint_estimate} and~\eqref{eqn:w+_IBP}, we obtain that
\begin{equation*}\begin{split}
&\int_{\Sigma_\lambda}|\nabla w^\lambda_+|^2\,dx=
-\int_{\Sigma_\lambda}\Delta w^\lambda\,w^\lambda_+|^2\,dx
\\
&\qquad\leq\int_{\Sigma_\lambda\times\Sigma_\lambda}
w^\lambda_+(x)w^\lambda_+(y)
\big(K(x,y)-K(x^\lambda,y)\big)\,dy\,dx\\
&\qquad\qquad+\int_{\Sigma_\lambda}w^\lambda_+(x)
\Big(\big(\omega(x)\cdot\nabla u(x)\big)_-
-\big(\omega(x^\lambda)\cdot\nabla u(x^\lambda)\big)_-\Big)\,dx.
\end{split}
\end{equation*}
Thereofore, using~\eqref{chewti4yfuewgfucsjak865943} for the kernel term and~\eqref{strongr3ufhake675493ghsej09876} for the wind term,
\begin{equation*}
\int_{\Sigma_\lambda}|\nabla w^\lambda_+|^2\,dx
\leq\int_{\Sigma_\lambda\times\Sigma_\lambda}
w^\lambda_+(x)w^\lambda_+(y)K(x,y)\,dy\,dx
+\|\omega\|_{L^\infty(\Omega)}
\int_{\Sigma_\lambda}w^\lambda_+|\nabla w^\lambda_+|\,dx.
\end{equation*}
From this, using the Cauchy-Schwarz inequality and recalling~\eqref{ALTEKE},
\begin{equation*}
\int_{\Sigma_\lambda}|\nabla w^\lambda_+|^2\,dx
\leq\|K\|_{L^2(\Omega\times\Omega)}
\|w^\lambda_+\|_{L^2(\Sigma_\lambda)}^2
+\|\omega\|_{L^\infty(\Omega)}
\|w^\lambda_+\|_{L^2(\Sigma_\lambda)}
\|\nabla w^\lambda_+\|_{L^2(\Sigma_\lambda)}.
\end{equation*}

From this and~\eqref{dtoLPOIN2}, we deduce that
\begin{equation}\label{dtoLPOIN2:PIS}
\int_{\Sigma_\lambda}|\nabla w^\lambda_+|^2\,dx
\leq\big(C_n^2\|K\|_{L^2(\Omega\times\Omega)}|E_\lambda|^{2/n}
+C_n\|\omega\|_{L^\infty(\Omega)}|E_\lambda|^{1/n}\Big)
\int_{\Sigma_\lambda}|\nabla w^\lambda_+|^2\,dx.
\end{equation}

Now we pick~$m_*>0$ such that
\begin{equation}\label{ASDFytwfhvjdshvlshk}C_n^2\|K\|_{L^2(\Omega\times\Omega)}m_*^{2/n}+C_n\|\omega\|_{L^\infty(\Omega)}m_*^{1/n}<1\end{equation}
and a compact set~$F\Subset\Sigma_{\lambda_0}$ with~$|\Sigma_{\lambda_0}\setminus F|<m_*/2$.
Since~$w^{\lambda_0}<0$ in~$F$, by continuity, there exists~$\eta\in(0,\lambda_0)$ such that, for every $\lambda\in[\lambda_0-\eta,\lambda_0]$,
$$w^\lambda<0\quad\hbox{in }F\qquad{\mbox{and}}\qquad |\Sigma_\lambda\setminus F|<m_*.$$
Thus $E_\lambda\subset\Sigma_\lambda\setminus F$ and therefore~$|E_\lambda|<m_*$. 

This observation and~\eqref{ASDFytwfhvjdshvlshk} entail that
$$ C_n^2\|K\|_{L^2(\Omega\times\Omega)}|E_\lambda|^{2/n}
+C_n\|\omega\|_{L^\infty(\Omega)}|E_\lambda|^{1/n}<1.$$
Namely, recalling~\eqref{dtoLPOIN2:PIS},
$$ \int_{\Sigma_\lambda}|\nabla w^\lambda_+|^2\,dx=0,$$
hence, by~\eqref{dtoLPOIN2}, $w^\lambda_+\equiv0$ for every~$\lambda\in[\lambda_0-\eta,\lambda_0]$.

Moreover, for every~$\mu\in(\lambda_0,a)$, we can find~$\lambda<\mu$ such that~$w^\nu\leq0$ in~$\Sigma_\nu$ for every~$\nu\in(\lambda,a)$, and in particular~$w^\mu\leq0$ in~$\Sigma_\mu$.

As a result,
$$w^\mu\leq0\quad{\mbox{in }}\Sigma_\mu\quad{\mbox{for every }}\mu\in(\lambda_0-\eta,a).$$
Accordingly, recalling~\eqref{deflambdazeromint84939},
$$\lambda_0\leq\lambda_0-\eta<\lambda_0,$$
which is a contradiction, and therefore
the claim in~\eqref{vewt430yugopew} is established.
    
    We observe that~\(w^{\lambda_{0}}(x)\leq 0\) in \( H_{\lambda_{0}}\). 
    By symmetry, using the same argument,
    one can check that~\(w^{\lambda_{0}}(-x_{1},x')\leq 0\) in the half-space~\(H_{\lambda_{0}}\).
    Then, by noting that \(w^{\lambda_{0}}\) is odd with respect to the hyperplane~$\{x_1=0\}$ we see that it must vanish identically and hence \(u\) is even with respect to the hyperplane~$\{x_1=0\}$.
    
For every $\lambda\in(0,a)$, the strong maximum principle and~\eqref{CANSDWA} entail that~$w^\lambda<0$ in~$\Sigma_\lambda$. 
Hence, taking $\lambda:=\frac{s+t}2$, we conclude that~$u(t,x')<u(s,x')$ whenever~$0\leq s<t$ and~$(t,x')\in\Omega$, as advertised.

Suppose now that~$\Omega$ is unbounded and satisfies~\eqref{eq:strip-wind}.
As in the bounded case, we may assume that~$u>0$ in~$\Omega$.

For every~$\lambda\in[0,a)$,
we show that
\begin{equation}\label{cnjwifui44567SDFGHbcrektg5yv68i45}
w^\lambda_+\in H^1_0(\Sigma_\lambda).\end{equation}
For this, since~$u\in H^1_0(\Omega)$, we can
take~$u_j\in C^\infty_c(\Omega)$ that converges to~$u$ in~$H^1_0(\Omega)$ as~$j\to+\infty$.
Since~$u\geq0$, we have that~$(u_j)_+\to u$ in~$H^1(\R^n)$.

For every~$\varepsilon>0$, we consider the function~$v_{j,\varepsilon}$
defined in~$H_\lambda$ as
$$v_{j,\varepsilon}(x):=\big((u_j)_+(x)-(u_j)_+(x^\lambda)-\varepsilon\big)_+.$$
We notice that the support of~$v_{j,\varepsilon}$
is contained in the support of~$(u_j)_+$, which, in turn, is contained in~$\Omega$.

Moreover, we observe that
$$|(u_j)_+(x)-(u_j)_+(x^\lambda)|
\leq2\operatorname{Lip}((u_j)_+)(x_1-\lambda).
$$
Thus, if~$v_{j,\varepsilon}(x)>0$,
$$\varepsilon<(u_j)_+(x)-(u_j)_+(x^\lambda)
\leq2\operatorname{Lip}((u_j)_+)(x_1-\lambda)$$
and therefore
\begin{equation*}\begin{split}
&\operatorname{supp}v_{j,\varepsilon}\subset
\left\{x\in\R^n\,\bigg\vert\,x_1-\lambda\geq\frac{\varepsilon}{2\operatorname{Lip}((u_j)_+)}\right\}\\
{\mbox{and }}\quad&
\operatorname{dist}(\operatorname{supp}v_{j,\varepsilon},T_\lambda)
\geq\frac{\varepsilon}{2\operatorname{Lip}((u_j)_+)}>0.
\end{split}\end{equation*}

All in all, we have that~$v_{j,\varepsilon}$ is a Lipschitz function
with compact support in~$\Sigma_\lambda$, and therefore it
belongs to~$H^1_0(\Sigma_\lambda)$.
Letting first~$\varepsilon\searrow0$ and then~$j\to+\infty$, we obtain
the desired claim in~\eqref{cnjwifui44567SDFGHbcrektg5yv68i45}.

We can now perform the same proof as in the bounded domain case,
noticing that our aim is to find a counterpart of formula~\eqref{dtoLPOIN2:PIS} in this setting.
To this end, we recall the notation introduced in~\eqref{dtoLDes33e2eltl2:AS2dSw20} and use~\eqref{dtoLDes33e2eltl2:AS2dSw2}
to infer that
the right-hand side of~\eqref{S2LM3D:W123r} belongs to~$L^2(\Sigma_\lambda)$.

Thanks to~\eqref{cnjwifui44567SDFGHbcrektg5yv68i45},
we can therefore test~\eqref{S2LM3D:W123r} against~$w_+^\lambda$.
Using~\eqref{chewti4yfuewgfucsjak865943} and recalling that~$w_+^\lambda$ vanishes outside~$E_\lambda$ (see~\eqref{PPPcnajw2345tgjhsgvajedfywug}), we find that
\begin{equation}\label{ASDFGt74i3gfuewguo98765}\begin{split}
\|\nabla w_+^\lambda\|_{L^2(\Sigma_\lambda)}^2
&\leq \int_{E_\lambda\times E_\lambda}K(x,y)w_+^\lambda(x)w_+^\lambda(y)\,dy\,dx
+\|\omega\|_{L^\infty(\Omega)}\int_{\Sigma_\lambda}w_+^\lambda|\nabla w_+^\lambda|\,dx\\
&\leq \|K\|_{L^2(E_\lambda\times E_\lambda)}\|w_+^\lambda\|_{L^2(\Sigma_\lambda)}^2
+\|\omega\|_{L^\infty(\Omega)}\|w_+^\lambda\|_{L^2(\Sigma_\lambda)}\|\nabla w_+^\lambda\|_{L^2(\Sigma_\lambda)}.
\end{split}\end{equation}

Furthermore, for every~$t\in(\lambda,a)$,
$$| w_+^\lambda(t,x')|^2=\left|\int_\lambda^t\partial_1 w_+^\lambda(s,x')\,ds\right|^2
\leq(a-\lambda)\int_\lambda^a|\partial_1 w_+^\lambda(s,x')|^2\,ds.$$
Integrating in~$t$ and~$x'$, we get
$$\| w_+^\lambda\|_{L^2(\Sigma_\lambda)}\leq(a-\lambda)\|\nabla  w_+^\lambda\|_{L^2(\Sigma_\lambda)}.$$
Consequently, using this information into~\eqref{ASDFGt74i3gfuewguo98765}, we find that
\begin{equation}\label{eq:strip-absorb}
\|\nabla w_+^\lambda\|_{L^2(\Sigma_\lambda)}^2\leq
\Big((a-\lambda)^2\|K\|_{L^2(E_\lambda\times E_\lambda)}
+(a-\lambda)\|\omega\|_{L^\infty(\Omega)}\Big)\|\nabla w_+^\lambda\|_{L^2(\Sigma_\lambda)}^2.
\end{equation}

Let~$\lambda_0$ be as in~\eqref{deflambdazeromint84939} and suppose that~$\lambda_0>0$.
By continuity, $w^{\lambda_0}\leq0$ in~$\Sigma_{\lambda_0}$.
The proof of~\eqref{CANSDWA} still applies since~$\ell(x')\leq a$ and, on almost every horizontal section,
the zero extension of~$u$ belongs to~$H^1(\R)$ and hence vanishes at the endpoints of the section.
Thus~\eqref{ewwtu43it67584GHJjejutiy4gi3876} and the strong maximum principle give that~$w^{\lambda_0}<0$ in~$\Sigma_{\lambda_0}$.
For each~$x\in\Sigma_{\lambda_0}$, by continuity, we have that~$w^\lambda(x)<0$ for~$\lambda$ sufficiently close to~$\lambda_0$.

If~$x_1<\lambda_0$, then~$x\notin\Sigma_\lambda$ for~$\lambda$ sufficiently close to~$\lambda_0$.
Hence~$\chi_{E_\lambda}\to0$ almost everywhere in~$\Omega$ as~$\lambda$ approaches~$\lambda_0$. Therefore,
by~\eqref{ALTEKE} and the dominated convergence theorem,
\begin{equation*}
\lim_{\lambda\nearrow\lambda_0}\|K\|_{L^2(E_\lambda\times E_\lambda)}^2
=\lim_{\lambda\nearrow\lambda_0}\int_{\Omega\times\Omega}|K(x,y)|^2
\chi_{E_\lambda}(x)\chi_{E_\lambda}(y)\,dy\,dx=0.
\end{equation*}

As a result, we see that
$$\lim_{\lambda\nearrow\lambda_0}
(a-\lambda)^2\|K\|_{L^2(E_\lambda\times E_\lambda)}
+(a-\lambda)\|\omega\|_{L^\infty(\Omega)}=
(a-\lambda_0)\|\omega\|_{L^\infty(\Omega)}<1,$$
thanks to~\eqref{eq:strip-wind}.

From this and~\eqref{eq:strip-absorb}
it follows that~$\|\nabla w^\lambda_+\|_{L^2(\Sigma_\lambda)}=0$, and hence~$w^\lambda_+=0$, for every~$\lambda$ in a left neighbourhood of~$\lambda_0$.
This contradicts~\eqref{deflambdazeromint84939}. Thus~$\lambda_0=0$, and symmetry and strict monotonicity follow as in the bounded case.
\end{proof}

\begin{proof}[Proof of Corollary~\ref{thm:symmetry_ball}]
In light of~\eqref{15BISjnefkwhguiw49876bmfdbLLP},
we can use Theorem~\ref{thm:symmetry_Wind} to show that \(u\) is symmetric in every direction and, if \(u\not\equiv0\), strictly decreasing away from the corresponding symmetry hyperplane. From here we may leverage the geometric argument (see for example Lemma 2.2 of~\cite{hopfDifferentialGeometryLarge1989}) that planar symmetry in every direction induces radial symmetry.
\end{proof}

\begin{proof}[Proof of Theorem~\ref{prop:whole-fire}]
Let~$A:=\{u>\Theta\}$ and~$f:=(u-\Theta)_+$. Since~$\Theta>0$ and~$u$
satisfies~\eqref{assumilimzero}, we have that~$A$ is a bounded set
and~$f$ is continuous with compact support. 

We first consider the dimensional cases~$n\in\{1,2\}$.
By~\eqref{assumilimzero2}, the function
\begin{equation}\label{ncjwqouyu4t43y87t9y43768guvwi}
h(x):=-\Delta u(x)=\int_{\R^n}f(y)K_0(|x-y|)\,dy\end{equation}
is non-negative and compactly supported, since both~$f$ and~$K_0$ have compact support.
We take~$R>0$ such that~$\operatorname{supp}h\subset B_R$ and set
$$M:=\int_{\R^n}h(x)\,dx\geq0
\qquad{\mbox{and}}\qquad 
\overline u(r):=\frac1{|\mathbb S^{n-1}|}\int_{\mathbb S^{n-1}}u(r\theta)\,d\theta.$$

For every~$r>R$, we have that
\begin{eqnarray*}
&&|\mathbb S^{n-1}|r^{n-1}\overline u'(r)
=r^{n-1}\int_{\mathbb S^{n-1}}\nabla u(r\theta)\cdot\theta\,d\theta
=\int_{\partial B_r}\nabla u\cdot\nu\,d\theta
=\int_{B_r}\Delta u\,dx=-M,
\end{eqnarray*}
where~$\nu$ is the outward unit normal.

Integrating in~$r$, we obtain that
\begin{equation}\label{eq:whole-low-dim-mean}
\overline u(r)-\overline u(R)
=-\frac{M}{|\mathbb S^{n-1}|}\int_R^r t^{1-n}\,dt
=\begin{cases}
-\frac{M}{2}(r-R)&\mbox{if }n=1,\\ 
-\frac{M}{2\pi}\log\dfrac rR&\mbox{if }n=2.
\end{cases}
\end{equation}

On the other hand, by~\eqref{assumilimzero},
$$\lim_{r\to+\infty}|\overline u(r)|\leq
\lim_{r\to+\infty}\sup_{|x|=r}|u(x)|=0.$$
Thus,
if~$M>0$, we obtain a contradiction with~\eqref{eq:whole-low-dim-mean}.

Accordingly, we conclude that~$M=0$ and therefore~$h\equiv0$.
That is, recalling~\eqref{ncjwqouyu4t43y87t9y43768guvwi},
we find that~$u$ is harmonic in~$\R^n$, and~\eqref{assumilimzero} gives~$u\equiv0$ by Liouville's theorem.
This proves the desired result in dimensions one and two.

In the remainder of the proof, we assume that~$n\geq3$.
In this case, if $A=\varnothing$, then we deduce from~\eqref{assumilimzero2}
that~$u$ is harmonic. This fact and~\eqref{assumilimzero} give that~$u\equiv0$, by Liouville's theorem. We may therefore assume that 
\begin{equation}\label{xfwqte56325tfgyeiw}
A\neq\varnothing.\end{equation}

Let~$k(x):=K_0(|x|)$ and~$\Gamma(x):=|x|^{2-n}/((n-2)|\mathbb S^{n-1}|)$ be the fundamental solution of~$-\Delta$.
If~$k\equiv0$, then~$u$ is harmonic and~\eqref{assumilimzero} gives~$u\equiv0$,
contradicting~\eqref{xfwqte56325tfgyeiw}. Hence we suppose that~$k\not\equiv0$.

With this notation, we have that~$u$ solves~$-\Delta u= k*f$, and therefore
\begin{equation}\label{345ftycbjwquifg47483}
{\mbox{$u-{ \Gamma}*(k*f)$ is harmonic in~$\R^n$.}}\end{equation}

We also set~$J:={\Gamma}*k$ and we show that
\begin{equation}\label{eq:whole-potential}
u(x)=J*f(x)=\int_{\R^n}J(x-y)f(y)\,dy .
\end{equation}
Indeed, $k*f$ is bounded and compactly supported, say, in~$B_R$, for some~$R>0$. Then, for every~$x\in\R^n\setminus B_{2R} $,
\[
0\leq {\Gamma}*(k*f)(x)\leq
\frac{(|x|/2)^{2-n}}{(n-2)|\mathbb S^{n-1}|}\|k*f\|_{L^1(\R^n)},
\] hence,
$$\lim_{|x|\to+\infty} {\Gamma}*(k*f)(x)=0.$$
This and~\eqref{assumilimzero} give that the function~$u-{\Gamma}*(k*f)$
tends to zero as~$|x|\to+\infty$.

From this and~\eqref{345ftycbjwquifg47483} we conclude that~$u-{\Gamma}*(k*f)$
vanishes identically, which, in turn, entails~\eqref{eq:whole-potential}.

In particular, the identity in~\eqref{eq:whole-potential} gives that~$u>0$,
since~$\Gamma>0$, $k\geq0$ is not identically zero, and~$f>0$ in~$A$. 

Now, we observe that~$J$ is bounded, since
\begin{eqnarray*}
|J(x)|&\leq& \int_{B_1}{ \Gamma}(y)k(x-y)\,dy+\int_{\R^n\setminus B_1}{ \Gamma}(y)k(x-y)\,dy\\&
\le&  \|k\|_{L^\infty(\R^n)}\int_{B_1}{ \Gamma}(y)\,dy +{\Gamma}(e_1)\|k\|_{L^1(\R^n)}\\&=&
\frac1{2(n-2)}
\|k\|_{L^\infty(\R^n)}  +{\Gamma}(e_1)\|k\|_{L^1(\R^n)}.
\end{eqnarray*}
Similarly, since
$$\nabla\Gamma(y)=-\frac{y}{|\mathbb S^{n-1}|\,|y|^n},$$
we have that
$$\int_{B_1}|\nabla\Gamma(y)|\,dy=1,$$
and therefore
\begin{equation}\label{fheu4SDFGHcnjwiuegtu4iy}  |\nabla J(x)|\leq\|k\|_{L^\infty(\R^n)}
+\frac{\|k\|_{L^1(\R^n)}}{|\mathbb S^{n-1}|}.\end{equation}

Moreover, $J$ is radial, since both~${ \Gamma}$ and~$k$ are so.
Accordingly, we write~$J(x)=j(|x|)$, for some bounded function~$j:[0,+\infty)\to[0,+\infty)$.

We now check that
\begin{equation}\label{cbjkwqigeiuwguiwe098765rwetgreiho}
{\mbox{$j'(r)<0$ for every~$r>0$.}}\end{equation}
Thanks to~\eqref{fheu4SDFGHcnjwiuegtu4iy}, we have that
\begin{equation}\label{eq:whole-zero-flux}
\lim_{\rho\searrow0}\rho^{n-1}j'(\rho)=0.
\end{equation}
Also, since~$-\Delta J=k$, 
\begin{eqnarray*}
&&-\big(t^{n-1}j'(t)\big)'
=-t^{n-1}j''(t)-(n-1)t^{n-2}j'(t)\\
&&\qquad=-t^{n-1}\left(j''(t)+\frac{n-1}{t}j'(t)\right)
=t^{n-1}K_0(t).
\end{eqnarray*}
Integrating from~$\rho$ to~$r$, we obtain
$$-r^{n-1}j'(r)+\rho^{n-1}j'(\rho)
=\int_\rho^r t^{n-1}K_0(t)\,dt.$$
Letting~$\rho\searrow0$ and using~\eqref{eq:whole-zero-flux}, we conclude that
\begin{equation}\label{eq:whole-radial-derivative}
-r^{n-1}j'(r)=\int_0^r t^{n-1}K_0(t)\,dt.
\end{equation}

Since~$K_0$ is non-negative and not identically zero, we can choose~$r_0>0$ with~$K_0(r_0)>0$.
By monotonicity, for every~$r>0$,
$$\int_0^r t^{n-1}K_0(t)\,dt
\geq K_0(r_0)\int_0^{\min\{r,r_0\}}t^{n-1}\,dt
=\frac{K_0(r_0)}{n}(\min\{r,r_0\})^n>0.$$
The statement in~\eqref{cbjkwqigeiuwguiwe098765rwetgreiho}
then follows from
this and~\eqref{eq:whole-radial-derivative}.

Now, for all~$x\in H_\lambda$, 
we compute from~\eqref{eq:whole-potential} that
\begin{eqnarray*}
u(x)&=&\int_{H_\lambda}\big(J(x-y)f(y)+J(x-y^\lambda)f(y^\lambda)\big)\,dy\\{\mbox{and }}\qquad
u(x^\lambda)&=&\int_{H_\lambda}\big(J(x^\lambda-y)f(y)+J(x^\lambda-y^\lambda)f(y^\lambda)\big)\,dy.
\end{eqnarray*}
The radial symmetry of~$J$ and the identities
$$|x-y^\lambda|=|x^\lambda-y|\qquad\mbox{and}\qquad
|x^\lambda-y^\lambda|=|x-y|$$
therefore give
\begin{equation}\label{eq:whole-reflection}
w^\lambda(x)=\int_{H_\lambda}
 \big(J(x-y)-J(x^\lambda-y)\big)\big(f(y)-f(y^\lambda)\big)\,dy .
\end{equation}

We observe that, for all~$x$, $y\in H_\lambda$,
\[
|x^\lambda-y|^2-|x-y|^2
=(2\lambda-x_1-y_1)^2-(x_1-y_1)^2=4(x_1-\lambda)(y_1-\lambda)>0.
\] This and~\eqref{cbjkwqigeiuwguiwe098765rwetgreiho} give that
\begin{equation}\label{eq:whole-reflection2}
 0< J(x-y)-J(x^\lambda-y)\le \|J\|_{L^\infty(\R^n)}.\end{equation}

Furthemore, setting
\[
D_\lambda:=\{y\in A\cap H_\lambda:u(y)>u(y^\lambda)\},
\]
we have that
$$0\leq\big(f(y)-f(y^\lambda)\big)_+
\leq\chi_{D_\lambda}(y)w^\lambda_+(y),$$
where we use the notation
$$ \chi_{D_\lambda}(x):=
\begin{cases}1&{\mbox{ if }}x\in D_\lambda,\\
0&{\mbox{ if }}x\in \R^n\setminus D_\lambda.\end{cases}$$

Using this observation and~\eqref{eq:whole-reflection2}
into~\eqref{eq:whole-reflection}, we find that
for every~$x\in H_\lambda$,
\begin{eqnarray*}
w^\lambda_+(x)
&\leq&\int_{D_\lambda}\big(J(x-y)-J(x^\lambda-y)\big)w^\lambda_+(y)\,dy\\
&\leq&\|J\|_{L^\infty(\R^n)}\int_{D_\lambda}w^\lambda_+(y)\,dy\\
&\leq&\|J\|_{L^\infty(\R^n)}|D_\lambda|\,
\|w^\lambda_+\|_{L^\infty(H_\lambda)}.
\end{eqnarray*}
Taking the supremum over~$x\in H_\lambda$ gives
\begin{equation}\label{eq:whole-absorb}
\|w^\lambda_+\|_{L^\infty(H_\lambda)}
\leq \|J\|_{L^\infty(\R^n)}|D_\lambda|\,
      \|w^\lambda_+\|_{L^\infty(H_\lambda)} .
\end{equation}
We point out that~$w^\lambda_+$ is bounded, since so is~$u$.

We also observe that if~$\lambda\geq\sup_{y\in A}y_1$,
then~$D_\lambda=\varnothing$ and therefore, by~\eqref{eq:whole-absorb}, $\|w^\lambda_+\|_{L^\infty(H_\lambda)}=0$, that is, $
w^\lambda\leq0$ in~$H_\lambda$.

We thus define
\begin{equation}\label{eq:whole-critical-plane}
c:=\inf\big\{\lambda\in\R\,\big\vert\,
w^\mu(x)\leq0\ \hbox{for every }\mu>\lambda\ \hbox{and }x\in H_\mu\big\}.
\end{equation}

Now, in light of~\eqref{assumilimzero}, for all~$y\in A$, we have that
$$\lim_{\mu\to-\infty}u(y^\mu)=0<u(y).$$
Consequently, there exists~$\mu_*<y_1$ such that, for every~$\mu\leq\mu_*$,
$$y\in H_\mu\qquad\hbox{and}\qquad
w^\mu(y)=u(y)-u(y^\mu)>\frac{u(y)}2>0.$$
It thereby follows from~\eqref{eq:whole-critical-plane} that
$$-\infty<\mu_*\leq c\leq\sup_{y\in A}y_1<+\infty.$$

Now, for any~$\mu>c$, we set~$\varepsilon:=(\mu-c)/2>0$.
By the definition of the infimum in~\eqref{eq:whole-critical-plane}, there exists~$\lambda$ such that
$$c\leq\lambda<c+\varepsilon=\frac{c+\mu}{2}<\mu$$
and
$$w^\nu(x)\leq0\quad\hbox{for every }\nu>\lambda\ \hbox{and }x\in H_\nu.$$
In particular,
$$w^\mu(x)\leq0\quad\hbox{for every }x\in H_\mu.$$
Hence, by continuity,
\begin{equation}\label{eq:whole-before-critical}
w^\mu(x)\leq0\qquad\hbox{for every }\mu\geq c\ \hbox{and }x\in H_\mu.
\end{equation}


Let now
$$U_\mu:=\{y\in H_\mu\,\vert\,f(y)<f(y^\mu)\}.$$
If~$U_\mu=\varnothing$, then~\eqref{eq:whole-reflection}
and~\eqref{eq:whole-reflection2} give that~$w^\mu\ge0$ in~$H_\mu$.
In conjunction with~\eqref{eq:whole-before-critical}, this entail that~$w^\mu\equiv0$ in~$H_\mu$.

If instead~$U_\mu\neq\varnothing$, then~$U_\mu$ is open and, for every~$x\in H_\mu$,
$$-w^\mu(x)=\int_{U_\mu}\big(J(x-y)-J(x^\mu-y)\big)
\big(f(y^\mu)-f(y)\big)\,dy>0.$$
Hence,
\begin{equation}\label{eq:whole-alternative}
{\mbox{either~$w^\mu\equiv0$ in~$H_\mu$,
or~$w^\mu(x)<0$ for every~$x\in H_\mu$.}}
\end{equation}

Suppose now that~$w^c<0$ in~$H_c$.
For every~$y\in A\setminus T_c$, by continuity, there exists~$\delta_y>0$ such that, for every~$\lambda\in(c-\delta_y,c)$,
\begin{equation*}
w^\lambda(y)<0\quad\hbox{ if }\;y_1>c\qquad{\mbox{and}}\qquad
\lambda>y_1\quad\hbox{ if }\;y_1<c.
\end{equation*}
In either case, $y\notin D_\lambda$. Thus,
by the dominated convergence theorem,
\begin{equation*}
\lim_{\lambda\nearrow c}|D_\lambda|
=\lim_{\lambda\nearrow c}\int_A\chi_{D_\lambda}(y)\,dy=0.
\end{equation*}

We can therefore choose~$\eta>0$ such that
$$\|J\|_{L^\infty(\R^n)}|D_\lambda|\leq\frac12
\quad\hbox{for every }\lambda\in(c-\eta,c).$$
For every such~$\lambda$, fwe obtain from~\eqref{eq:whole-absorb}
that~$
\|w^\lambda_+\|_{L^\infty(H_\lambda)}=0$,
and hence~$w^\lambda\leq0$ in~$H_\lambda$.

Together with~\eqref{eq:whole-before-critical}, this gives that
$$
w^\mu(x)\leq0\qquad\hbox{for every }\mu> c-\eta\ \hbox{and }x\in H_\mu, $$
which contradicts the minimality of~$c$ in~\eqref{eq:whole-critical-plane}.

Consequently, by~\eqref{eq:whole-alternative}, we have that~$w^c\equiv0$ in~$H_c$, namely~$u(x)=u(x^c)$
for every~$x\in\R^n$.

Now, if~$\mu>c$ and~$w^\mu\equiv0$ in~$H_\mu$, then,
for every~$x\in\R^n$,
$$u(x)=u(x^c)=u\big((x^c)^\mu\big)
=u\big(x+2(\mu-c)e_1\big).$$
Iterating and using~\eqref{assumilimzero}, we obtain that
$$0<u(x)=\lim_{m\to+\infty}u\big(x+2m(\mu-c)e_1\big)=0,$$
a contradiction.

Therefore, by~\eqref{eq:whole-alternative},
\begin{equation}\label{eq:whole-strict-planes}
w^\mu(x)<0\qquad\hbox{for every }\mu>c\ \hbox{and }x\in H_\mu.
\end{equation}

We now apply the same argument in every direction~$e\in\mathbb S^{n-1}$.
Writing
$$R_{e,\lambda}(x):=x+2(\lambda-x\cdot e)e,$$
we obtain~$c_e\in\R$ such that
\begin{equation}\label{eq:whole-directions}
\begin{split}&
u(R_{e,c_e}(x))=u(x)\qquad\hbox{for every }x\in\R^n,\\
{\mbox{and }}\quad&u(x)<u(R_{e,\lambda}(x))\qquad\hbox{if }\lambda>c_e\ \hbox{and }x\cdot e>\lambda.
\end{split}
\end{equation}
In particular, $R_{e,c_e}(A)=A$. Therefore, changing variables, we find that
\begin{eqnarray*}
\int_A y\cdot e\,dy
&=&\int_A R_{e,c_e}(y)\cdot e\,dy=\int_A(2c_e-y\cdot e)\,dy
=2c_e|A|-\int_A y\cdot e\,dy.
\end{eqnarray*}
Hence,
$$c_e=\frac1{|A|}\int_A y\cdot e\,dy=x_*\cdot e.$$

Now let~$z\neq w$ satisfy~$|z-x_*|=|w-x_*|$ and set~$e:=(z-w)/|z-w|$.
Then
$$2(z-x_*)\cdot e=|z-w|,$$
and therefore
$$R_{e,c_e}(z)=z-2\big((z-x_*)\cdot e\big)e=z-(z-w)=w.$$
By~\eqref{eq:whole-directions}, we conclude that~$u(z)=u(w)$, proving radial symmetry about~$x_*$.

Finally, for~$0\leq s<t$ and~$e\in\mathbb S^{n-1}$, let
$$\lambda:=c_e+\frac{s+t}2>c_e.$$
Then
$$(x_*+te)\cdot e=c_e+t>\lambda $$ and
$$
R_{e,\lambda}(x_*+te)=x_*+te+(s-t)e=x_*+se.$$
Using again~\eqref{eq:whole-directions}, we obtain
$$u(x_*+te)<u(x_*+se),$$
as desired.
\end{proof}

\section*{Acknowledgments}
This work has been supported by the
Australian Research Council DP250101080.

\bibliographystyle{abbrv}
\bibliography{MPBushfireBibliography}

\end{document}